\documentclass[12pt]{amsart}
\usepackage[T1]{fontenc}
\usepackage[margin=2.50cm]{geometry}
\usepackage{amssymb}
\usepackage{dsfont}
\usepackage{mathrsfs}
\usepackage[shortlabels]{enumitem}
\setlist[enumerate]{leftmargin=*}
\usepackage[hidelinks]{hyperref}

\newtheorem{theorem}{Theorem}[section]
\newtheorem{corollary}[theorem]{Corollary}
\newtheorem{lemma}[theorem]{Lemma}
\newtheorem{proposition}[theorem]{Proposition}
\theoremstyle{definition}
\newtheorem{definition}[theorem]{Definition}
\newtheorem{remark}[theorem]{Remark}

\numberwithin{equation}{section}

\newcommand{\bN}{\mathbb{N}}
\newcommand{\bZ}{\mathbb{Z}}
\newcommand{\bR}{\mathbb{R}}
\newcommand{\bE}{\mathbb{E}}
\newcommand{\cM}{\mathcal{M}}
\newcommand{\charfun}{\mathds{1}}
\newcommand{\splinespace}{\mathsf{S}}
\newcommand{\dif}{\mathop{}\!\mathrm{d}}
\DeclareMathOperator{\lin}{span}
\DeclareMathOperator{\supp}{supp}
\DeclareMathOperator{\dist}{dist}

\allowdisplaybreaks

\begin{document}

\title[Projector martingales and the Radon-Nikod\'ym property]{A martingale convergence
theorem for orthogonal projectors and the Radon-Nikod\'ym property}
\date{}

\author[M. Passenbrunner]{Markus Passenbrunner}
\address{Institute of Analysis, Johannes Kepler University Linz, Altenberger Strasse 69,
4040 Linz, Austria}
\email{markus.passenbrunner@jku.at}


\begin{abstract}
    Let $\Omega$ be a second countable locally compact Hausdorff space with a Borel
    measure $\lambda$ that is finite on compact sets, and let $(P_j)$ be the orthogonal
    projectors onto an increasing sequence of closed subspaces of $L^2(\Omega,\lambda)$,
    given by kernels satisfying suitable regularity and decay conditions. We show that, if
    the Banach space $X$ has the Radon-Nikod\'ym property (RNP), every bounded sequence
    $(g_n)$ in $L^1_X(\Omega,\lambda)$ with $P_mg_n=g_m$ for $m\le n$ converges almost
    everywhere. The limit is the Radon-Nikod\'ym derivative of the absolutely continuous
    part of a canonically defined vector measure. Conversely, if $\lambda$ is not purely
    atomic, almost everywhere convergence of all such sequences implies that $X$ has the
    RNP, which yields a characterization of the RNP in terms of $(P_j)$. As an
    application, we obtain this characterization for wavelet projectors on $\mathbb{R}^d$,
    where the scaling function may be discontinuous as in the Haar case. Moreover, the
    known characterization for orthogonal (tensor product) spline projectors is recovered
    in the case of mesh tending to zero.
\end{abstract}

\maketitle

\section{Introduction}

The Radon-Nikod\'ym theorem from measure theory does not extend to vector measures with
values in an arbitrary Banach space $X$, and the Banach spaces for which it does are said
to have the Radon-Nikod\'ym property (RNP). This property plays a central role in the
geometry of Banach spaces and admits many equivalent descriptions, see the book by
J.~Diestel and J.~J.~Uhl~\cite{DU}. One of the most prominent ones is due to
S.~D.~Chatterji~\cite{Ch}: a Banach space $X$ has the RNP if and only if every martingale
bounded in the Bochner space $L^1_X$ converges almost everywhere, see
also~\cite[Chapter~V]{DU}. In other words, the RNP is exactly what is needed to extend the
martingale convergence theorem to vector-valued functions. It is natural to ask whether
the conditional expectations can be replaced by other sequences of operators. Such
characterizations are known, for instance, for Poisson integrals, due to A.~V.~Bukhvalov
and A.~A.~Danilevich~\cite{BD} and W.~Hensgen~\cite{He} (see also the book by
G.~Pisier~\cite[Chapter~3]{Pi}), and for orthogonal projectors onto spline spaces with
arbitrary knots, due to P.~F.~X.~M\"uller and the author~\cite{MP} and the
author~\cite{Pa20}, and in the tensor product case due to the author~\cite{Pa24}.

In this article, we give a general framework for such characterizations, which covers
martingales and spline projectors on nested grids with mesh tending to zero, extends to
Poisson integrals in the upper half-space, and yields new instances such as wavelet
projectors. Let $\Omega$ be a second countable locally compact Hausdorff space with a
Borel measure $\lambda$ that is finite on compact sets, and let $P=(P_j)$ be the sequence
of orthogonal projectors onto an increasing sequence of closed subspaces of
$L^2(\Omega,\lambda)$. In analogy with martingales, we call a sequence $(g_n)$ in
$L^1_X(\Omega,\lambda)$ a \emph{$P$-martingale} if $P_mg_n=g_m$ for $m\le n$. Our main
result, Theorem~\ref{thm:main}, holds under appropriate conditions on the kernels $K_j$ of
the projectors $P_j$, which allow discontinuities on closed null sets as for the Haar
wavelet or piecewise constant splines. It states that, if $\lambda$ is not purely atomic,
a Banach space $X$ has the RNP if and only if every $P$-martingale bounded in $L^1_X$
converges almost everywhere.

As in the martingale case, the starting point of the proof is the Lebesgue decomposition
of a canonically defined vector measure $\nu$. The main difficulty is to relate $g_m$ to
$\nu$ when the kernels are discontinuous. For continuous kernels, we have $g_m(x)=\int
K_m(x,y)\dif\nu(y)$, but this identity fails in general for discontinuous kernels
(Remark~\ref{rem:haar}), since $\nu$ arises as a weak$^*$-limit involving only continuous
functions. Our main new ingredient is a representation formula with a defect term
(Theorem~\ref{thm:repr}), valid in every Banach space: the error is controlled by the mass
that a weak$^*$-cluster point of $(\|g_n\|_X\dif\lambda)$ puts on the discontinuity sets
of the kernels. To make this work, we use upper semicontinuous majorants of the kernels,
which allow us to pass to weak$^*$-limits from above (Lemma~\ref{lem:usc}), and the defect
is then treated together with the singular part of $\nu$.

The abstract setting does not use any group structure or dilations; these are only used to
verify the assumptions in concrete cases. In Section~\ref{sec:examples}, we treat two
classes of examples. For wavelet projectors on $\bR^d$ (Corollary~\ref{cor:wavelet}), the
almost everywhere convergence of $P$-martingales bounded in $L^1_X$ and the resulting
characterization of the RNP are new to the best of our knowledge. For the convergence of
$P_jf$ with $f\in L^1$, see the work of S.~E.~Kelly, M.~A.~Kon and
L.~A.~Raphael~\cite{KKR} and the book by E.~Hern\'andez and
G.~Weiss~\cite[Section~5.4]{HW}. The scaling function may be discontinuous, as in the Haar
case, where the operators $P_j$ are the conditional expectations with respect to the
dyadic cubes and Theorem~\ref{thm:main} contains the dyadic case of Chatterji's theorem.
The characterization also extends to projectors that add the wavelets of each level
gradually (Remark~\ref{rem:waveletsums}).

Orthogonal spline projectors are treated in Corollary~\ref{cor:spline}. Here, the
characterization is known from~\cite{MP,Pa20} in dimension one and from~\cite{Pa24} for
tensor products, even for arbitrary knot sequences. For mesh tending to zero, it is a
special case of Theorem~\ref{thm:main}, by the maximal inequality of~\cite{Pa24}. This
includes piecewise constant splines in some or all directions.

Further examples can be treated whenever the kernels admit majorants satisfying a weak
type $(1,1)$ maximal inequality and a localization property, for instance the
multiresolution analyses on spaces of homogeneous type constructed by P.~Auscher and
T.~Hyt\"onen~\cite{AH}. Moreover, the proof that the RNP implies almost everywhere
convergence does not use that the operators $P_j$ are projectors and only needs mild
substitutes for the symmetry of the kernels. Thus, this implication extends to
non-symmetric kernels, as for biorthogonal wavelets. With a slight modification, the
framework also yields the characterization of the RNP by harmonic functions $u$ in the
upper half-space with $\sup_{t>0}\|u(\cdot,t)\|_{L^1_X}<\infty$. Both extensions are
discussed in Section~\ref{sec:extensions}.

\section{Preliminaries}

\subsection{Vector measures and the Radon-Nikod\'ym property}\label{sec:vm}
We only recall the notions and results needed below; for more information on vector
measures and Bochner integrals, we refer to the book~\cite{DU}.

Let $(\Omega,\mathscr F)$ be a measurable space and $X$ a Banach space. A \emph{vector
measure} is a $\sigma$-additive map $\nu:\mathscr F\to X$. Its \emph{variation} is the set
function
\[
    |\nu|(E)=\sup_\pi\sum_{A\in\pi}\|\nu(A)\|_X,\qquad E\in\mathscr F,
\]
where the supremum is taken over all finite partitions $\pi$ of $E$ into sets of $\mathscr
F$. The vector measure $\nu$ is of \emph{bounded variation} if $|\nu|(\Omega)<\infty$. In
this case, $|\nu|$ is a finite positive measure. If $\mu$ is a positive measure on
$\mathscr F$, then $\nu$ is called \emph{$\mu$-continuous} if $\nu(E)=0$ for every
$E\in\mathscr F$ with $\mu(E)=0$.

We use two kinds of integrals, both defined via simple functions. Let $\mu$ be a positive
measure on $\mathscr F$. A function $g:\Omega\to X$ is called \emph{strongly measurable}
if it is the $\mu$-almost everywhere limit of simple functions
$\sum_{i=1}^N\charfun_{E_i}x_i$ with $E_i\in\mathscr F$ and $x_i\in X$, where $\charfun_E$
denotes the indicator function of a set $E$. It is called \emph{weakly measurable} if
$x^*\circ g$ is $\mu$-measurable for every $x^*\in X^*$. By Pettis' measurability
theorem~\cite[Theorem~II.1.2]{DU}, $g$ is strongly measurable if and only if it is weakly
measurable and there is a $\mu$-null set $N$ such that $g(\Omega\setminus N)$ is
separable. A strongly measurable function $g$ is \emph{Bochner integrable} if
$\int\|g\|_X\dif\mu<\infty$, and then its \emph{Bochner integral} $\int g\dif\mu$ is the
limit of $\int s_k\dif\mu$ for simple functions $s_k$ with $\int\|g-s_k\|_X\dif\mu\to0$,
where $\int\sum_i\charfun_{E_i}x_i\dif\mu=\sum_i\mu(E_i)x_i$ for pairwise disjoint sets
$E_i$ with $\mu(E_i)<\infty$. For $1\le p\le\infty$, we denote by $L^p_X(\mu)$ the space
of (equivalence classes of) strongly measurable functions $g$ with $\|g\|_X\in L^p(\mu)$.
Thus, $L^1_X(\mu)$ is the space of Bochner integrable functions, and the algebraic tensor
product $L^1(\mu)\otimes X$, i.e., the space of functions $\sum_{i=1}^Nf_ix_i$ with
$f_i\in L^1(\mu)$ and $x_i\in X$, is dense in $L^1_X(\mu)$.

Similarly, for a vector measure $\nu$ of bounded variation and a scalar simple function
$s=\sum_{i=1}^Na_i\charfun_{E_i}$ with pairwise disjoint $E_i\in\mathscr F$, we put $\int
s\dif\nu=\sum_{i=1}^Na_i\nu(E_i)$. Since $\|\int s\dif\nu\|_X\le\int|s|\dif|\nu|$ and
simple functions are dense in $L^1(|\nu|)$, this extends uniquely to a bounded linear
operator from $L^1(|\nu|)$ to $X$ with
\[
    \Big\|\int f\dif\nu\Big\|_X\le\int|f|\dif|\nu|,\qquad f\in L^1(|\nu|),
\]
and $x^*(\int f\dif\nu)=\int f\dif(x^*\nu)$ for every $x^*\in X^*$.

\begin{definition}
    A Banach space $X$ has the \emph{Radon-Nikod\'ym property (RNP)} if for every finite
    measure space $(\Omega,\mathscr F,\mu)$ and every $\mu$-continuous vector measure
    $\nu:\mathscr F\to X$ of bounded variation, there exists a function $f\in L^1_X(\mu)$
    with
    \[
        \nu(E)=\int_Ef\dif\mu,\qquad E\in\mathscr F.
    \]
\end{definition}

If $\mu$ is only $\sigma$-finite, the same conclusion holds: we apply the definition to
the finite measure $w\dif\mu$ with $w\in L^1(\mu)$ and $w>0$.

\begin{theorem}[Lebesgue decomposition, {\cite[Theorem~I.5.9]{DU}}]\label{thm:LD}
    Let $\nu:\mathscr F\to X$ be a vector measure of bounded variation and let $\mu$ be a
    $\sigma$-finite positive measure on $\mathscr F$. Then there are unique vector
    measures $\nu_c$ and $\nu_s$ with $\nu=\nu_c+\nu_s$ such that $\nu_c$ is
    $\mu$-continuous and $|\nu_s|$ and $\mu$ are mutually singular. Moreover,
    $|\nu|=|\nu_c|+|\nu_s|$.
\end{theorem}

A bounded linear operator $T:L^1(\mu)\to X$ is called \emph{representable} if there is a
strongly measurable, essentially bounded function $g:\Omega\to X$ with $Tf=\int gf\dif\mu$
for all $f\in L^1(\mu)$. We denote by $\lambda_1$ Lebesgue measure on $[0,1]$ and write
$L^1[0,1]=L^1(\lambda_1)$.

\begin{theorem}[{\cite[Corollary~V.3.8 and Theorem~III.1.5]{DU}}]\label{thm:repop}
    A Banach space $X$ has the RNP if and only if every bounded linear operator
    $T:L^1[0,1]\to X$ is representable.
\end{theorem}
Here, \cite[Corollary~V.3.8]{DU} shows that it suffices to verify the definition of the
RNP for $\lambda_1$, and~\cite[Theorem~III.1.5]{DU} shows that this is equivalent to the
representability of all bounded linear operators from $L^1[0,1]$ to $X$.

\subsection{Measures on locally compact spaces}
\emph{From now on, $\Omega$ is always a second countable locally compact Hausdorff space
with Borel $\sigma$-algebra $\mathscr B$, and $\lambda$ is a Borel measure on $\Omega$
which is finite on compact sets and satisfies $\supp\lambda=\Omega$.}

The assumption $\supp\lambda=\Omega$ is no restriction, since otherwise we can replace
$\Omega$ by the closed set $\supp\lambda$. We write $L^p=L^p(\Omega,\lambda)$ and
$L^p_X=L^p_X(\lambda)$, and $\|f\|_\infty$ for the essential supremum of $|f|$ with
respect to $\lambda$. Moreover, $M(\Omega)$ denotes the space of finite signed Borel
measures on $\Omega$ with the total variation norm $\|\mu\|=|\mu|(\Omega)$. A function $u$
on $\Omega$ \emph{vanishes at infinity} if the set $\{|u|\ge\varepsilon\}$ is relatively
compact for every $\varepsilon>0$, and $C_0(\Omega)$ and $C_c(\Omega)$ denote the
continuous functions vanishing at infinity and with compact support, respectively. We
write $\mu|_E$ for the restriction of a measure $\mu$ to a set $E$. Unless stated
otherwise, the terms \emph{almost everywhere} and \emph{null set} refer to $\lambda$, and
integrals without a specified domain of integration are taken over $\Omega$.

The following facts are standard and can be found in the books of V.~I.~Bogachev~\cite{Bo}
and G.~B.~Folland~\cite{Fo}; for the regularity in (ii), see~\cite[Theorem~7.8]{Fo}, and
for (iv), see~\cite[Theorem~9.2.2]{Bo}.

\begin{theorem}\label{thm:lcfacts}
    The following statements hold.
    \begin{enumerate}[(i)]
        \item The space $\Omega$ is Polish, and $\lambda$ is $\sigma$-finite.
        \item Let $\mu$ be a Borel measure on $\Omega$ which is finite on compact sets,
        for instance $\lambda$ or a finite Borel measure. Then $\mu$ is regular, i.e., the
        measure of every Borel set is approximated from inside by compact sets and from
        outside by open sets. Moreover, $C_c(\Omega)$ is dense in $L^1(\mu)$,
        implying that $C_c(\Omega)\otimes X$ is dense in $L^1_X$.
        \item The space $C_0(\Omega)$ is separable, and its dual is $M(\Omega)$.
        \item Let $S\subseteq\Omega$ be a Borel set with $0<\lambda(S)<\infty$ such that
        $\lambda$ has no atoms in $S$. Then, after removing a $\lambda$-null set from $S$
        and a $\lambda_1$-null set from $[0,1]$, there is a bijection $\phi:S\to[0,1]$
        such that $\phi$ and $\phi^{-1}$ are Borel measurable and
        \[
            \lambda(\phi^{-1}(E))=\lambda(S)\lambda_1(E)
            \qquad\text{for all Borel sets }E\subseteq[0,1].
        \]
    \end{enumerate}
\end{theorem}

In this article, weak$^*$-convergence of measures always refers to the duality in (iii).
For the following representation of dominated operators, see N.~Dinculeanu~\cite[\S19,
Theorem~2]{Di}; we include the short proof.

\begin{theorem}\label{thm:dom}
    Let $\mu$ be a finite positive Borel measure on $\Omega$, and let $T:C_0(\Omega)\to X$
    be a linear operator with
    \[
        \|Tf\|_X\le\int|f|\dif\mu,\qquad f\in C_0(\Omega).
    \]
    Then there is a unique vector measure $\nu:\mathscr B\to X$ of bounded variation with
    $Tf=\int f\dif\nu$ for all $f\in C_0(\Omega)$. Moreover, $|\nu|\le\mu$.
\end{theorem}
\begin{proof}
    Since $C_0(\Omega)$ is dense in $L^1(\mu)$, $T$ extends to $L^1(\mu)$ with the same
    bound. Put $\nu(E)=T(\charfun_E)$ for $E\in\mathscr B$. Then $\|\nu(E)\|_X\le\mu(E)$,
    so that $\nu$ is $\sigma$-additive with $|\nu|\le\mu$, and $Tf=\int f\dif\nu$ for all
    $f\in L^1(\mu)$. For the uniqueness, let $x^*\in X^*$. Then $\int
    f\dif(x^*\nu)=x^*(Tf)$ for all $f\in C_0(\Omega)$, so that $T$ determines $x^*\nu\in
    M(\Omega)$ and, as $x^*$ is arbitrary, also $\nu$.
\end{proof}

We also need two approximation results for measures. The first one approximates a measure
by $\lambda$-continuous measures, and the second one compares integrals of upper
semicontinuous functions with respect to weak$^*$-convergent measures.

\begin{lemma}\label{lem:approx}
    For every finite positive Borel measure $\theta$ on $\Omega$, there are functions
    $f_k\ge0$ in $L^1$ with $\|f_k\|_{L^1}=\theta(\Omega)$ such that
    \[
        \lim_{k\to\infty}\int\varphi f_k\dif\lambda=\int\varphi\dif\theta
    \]
    for every bounded continuous function $\varphi$.
\end{lemma}
For Lebesgue measure on $\bR^d$, this is well known and follows by convolution with an
approximate identity. For the convenience of the reader, we include the short proof in the
present setting.
\begin{proof}
    Fix a compatible metric $\rho$ on $\Omega$, which exists by
    Theorem~\ref{thm:lcfacts}\,(i), and let $k\in\bN$ and let $(z_i)$ be a dense sequence
    in $\Omega$. The sets $Q_i=B(z_i,1/k)\setminus\bigcup_{\ell<i}B(z_\ell,1/k)$ form a
    partition of $\Omega$ into Borel sets of diameter at most $2/k$. For each nonempty
    $Q_i$, we choose an open ball $B_i$ of radius at most $1/k$ centered at a point of
    $Q_i$ such that $\lambda(B_i)<\infty$, which is possible since $\Omega$ is locally
    compact and $\lambda$ is finite on compact sets. Since $\supp\lambda=\Omega$, we also
    have $\lambda(B_i)>0$. The function
    $f_k=\sum_i\theta(Q_i)\lambda(B_i)^{-1}\charfun_{B_i}$ satisfies
    $\|f_k\|_{L^1}=\theta(\Omega)$ and
    \[
        \int\varphi f_k\dif\lambda-\int\varphi\dif\theta
        =\sum_i\frac1{\lambda(B_i)}\int_{B_i}\int_{Q_i}\big(\varphi(y)-\varphi(z)\big)
        \dif\theta(z)\dif\lambda(y).
    \]
    The absolute value of this is at most $\int h_k\dif\theta$ with the step function
    \[
        h_k=\sum_i\sup\{|\varphi(y)-\varphi(z)|:y\in B_i,\ z\in Q_i\}\,\charfun_{Q_i}.
    \]
    Since $\rho(y,z)\le3/k$ for $y\in B_i$ and $z\in Q_i$, the continuity of $\varphi$
    gives $h_k\to0$ pointwise. As $h_k\le2\|\varphi\|_\infty$, we obtain $\int
    h_k\dif\theta\to0$ by dominated convergence.
\end{proof}

\begin{lemma}\label{lem:usc}
    Let $\mu_k,\mu\in M(\Omega)$ be positive measures with $\mu_k\to\mu$ weak$^*$, and let
    $u\ge0$ be a bounded upper semicontinuous function which vanishes at infinity. Then
    \[
        \limsup_{k\to\infty}\int u\dif\mu_k\le\int u\dif\mu.
    \]
\end{lemma}
This is a version of the portmanteau theorem~\cite[Theorem~8.2.3]{Bo} for
weak$^*$-convergence instead of weak convergence of measures; we include the short proof.
\begin{proof}
    We first show that $\limsup_k\mu_k(K)\le\mu(K)$ for every compact set $K$. Let
    $\varepsilon>0$. By the regularity of $\mu$, there is an open set $U\supseteq K$ with
    $\mu(U)\le\mu(K)+\varepsilon$, and by Urysohn's lemma, there is $\varphi\in
    C_c(\Omega)$ with $\charfun_K\le\varphi\le\charfun_U$. Hence,
    \[
        \limsup_{k\to\infty}\mu_k(K)\le\lim_{k\to\infty}\int\varphi\dif\mu_k
        =\int\varphi\dif\mu
        \le\mu(K)+\varepsilon.
    \]
    For $s>0$, the set $\{u\ge s\}$ is closed, since $u$ is upper semicontinuous, and
    relatively compact, since $u$ vanishes at infinity, and thus compact. Let $M=\sup u$
    and $c=\sup_k\mu_k(\Omega)$, which is finite since weak$^*$-convergent sequences are
    bounded. Since $u(y)=\int_0^M\charfun_{\{u\ge s\}}(y)\dif s$, Fubini's theorem yields
    $\int u\dif\theta=\int_0^M\theta(\{u\ge s\})\dif s$ for every finite positive Borel
    measure $\theta$ (the layer cake formula). Applying this to $\mu_k$ and Fatou's lemma
    to the nonnegative functions ${s\mapsto c-\mu_k(\{u\ge s\})}$ on $[0,M]$, we obtain
    \[
        \limsup_{k\to\infty}\int u\dif\mu_k
        =\limsup_{k\to\infty}\int_0^M\mu_k(\{u\ge s\})\dif s
        \le\int_0^M\limsup_{k\to\infty}\mu_k(\{u\ge s\})\dif s,
    \]
    and by the first step, the right-hand side is at most $\int_0^M\mu(\{u\ge s\})\dif
    s=\int u\dif\mu$.
\end{proof}

\section{The setting and the main result}\label{sec:setting}

\subsection{Projectors and conditions on their kernels}\label{sec:conditions}
Let $V_1\subseteq V_2\subseteq\cdots$ be closed subspaces of $L^2=L^2(\Omega,\lambda)$ and
let $P_j$ be the orthogonal projector onto $V_j$; we write $P=(P_j)_{j\in\bN}$. We assume
that $P_j$ is given by a symmetric kernel, i.e., there are Borel functions
$K_j:\Omega\times\Omega\to\bR$ with $K_j(x,y)=K_j(y,x)$ such that
\[
    P_jf(x)=\int K_j(x,y)f(y)\dif\lambda(y)
\]
for $f\in L^1\cap L^2$ and almost every $x$. We impose the following conditions on the
kernels $K_j$.

\begin{enumerate}[(H1)]
    \item \emph{Regularity:} There are closed sets $D_j\subseteq\Omega$ with
    $\lambda(D_j)=0$ such that, for every $x\in\Omega$, the function $y\mapsto K_j(x,y)$
    is continuous at every point of $\Omega\setminus D_j$.
    \item \emph{Majorant:} There are Borel functions
    $\Psi_j:\Omega\times\Omega\to[0,\infty)$ with
    \[
        |K_j(x,y)|\le\Psi_j(x,y),\qquad x\in\Omega,\ y\in\Omega\setminus D_j,
    \]
    such that, for every $x\in\Omega$, the function $\Psi_j(x,\cdot)$ is upper
    semicontinuous and vanishes at infinity. There is a constant $C_\Psi$ such that
    $\int\Psi_j(x,y)\dif\lambda(y)\le C_\Psi$ for all $x\in\Omega$ and $j\in\bN$.
    Moreover, we require:
    \begin{enumerate}[(a)]
        \item \emph{localization:} for every finite positive Borel measure $\theta$ and
        every closed set $F\subseteq\Omega$,
        \[
            \lim_{j\to\infty}\int_F\Psi_j(x,y)\dif\theta(y)=0
            \qquad\text{for almost every }x\in\Omega\setminus F,
        \]
        \item \emph{maximal inequality for measures:} there is a constant $C_\cM$ such
        that for every finite positive Borel measure $\theta$ and every $t>0$,
        \[
            \lambda\Big(\Big\{x:\sup_j\int\Psi_j(x,y)\dif\theta(y)>t\Big\}\Big)
            \le\frac{C_\cM\,\theta(\Omega)}t.
        \]
    \end{enumerate}
    \item \emph{Uniform approximation:} For every $f\in C_c(\Omega)$, we have
    \[
        \lim_{j\to\infty}\|P_jf-f\|_\infty=0.
    \]
\end{enumerate}

These conditions allow us to extend $P_j$ to a bounded operator on $L^1_X$ for every
Banach space $X$, as we now show. Since $\lambda(D_j)=0$, (H2) and the symmetry of $K_j$
give the kernel bounds
\begin{equation}\label{eq:rowcol}
    \int|K_j(x,y)|\dif\lambda(y)\le C_\Psi\quad(x\in\Omega),
    \qquad\int|K_j(x,y)|\dif\lambda(x)\le C_\Psi\quad(y\in\Omega).
\end{equation}
Let $X$ be a Banach space and $g\in L^1_X$. The function $\Psi_j(x,\cdot)$ is bounded,
since it is upper semicontinuous and vanishes at infinity. Since
$|K_j(x,\cdot)|\le\Psi_j(x,\cdot)$ almost everywhere, we thus have the majorant estimate
\begin{equation}\label{eq:Pjbound}
    \int\|K_j(x,y)g(y)\|_X\dif\lambda(y)\le\int\Psi_j(x,y)\|g(y)\|_X\dif\lambda(y)<\infty
\end{equation}
for all $x$ and $j$. Hence, the Bochner integral
\[
    P_jg(x)=\int K_j(x,y)g(y)\dif\lambda(y)
\]
exists, and its norm is bounded by the right-hand side of \eqref{eq:Pjbound}. To see that
$P_jg$ is strongly measurable, we use Pettis' measurability theorem. For $x^*\in X^*$, the
function $x^*\circ P_jg=\int K_j(\cdot,y)\,x^*(g(y))\dif\lambda(y)$ is measurable by
Fubini's theorem, which applies by the second bound in \eqref{eq:rowcol}. Since $g$ is
strongly measurable, there is a closed separable subspace $X_0\subseteq X$ with $g(y)\in
X_0$ for almost every $y$, so that $P_jg(x)\in X_0$ for all $x$. Finally, the second bound
in \eqref{eq:rowcol} gives $\|P_jg\|_{L^1_X}\le C_\Psi\|g\|_{L^1_X}$, so that the
operators $P_j$ are bounded on $L^1_X$.

\subsection{\texorpdfstring{$P$}{P}-martingales and the main result}\label{sec:mainresult}
\begin{definition}
    A sequence $(g_n)$ in $L^1_X$ is called a \emph{$P$-martingale}, or a martingale with
    respect to $P=(P_j)$, if $P_mg_n=g_m$ for all $m\le n$.
\end{definition}

The following theorem is our main result. As for martingales, it characterizes the RNP of
a Banach space $X$ by the almost everywhere convergence of all $P$-martingales bounded in
$L^1_X$.

\begin{theorem}\label{thm:main}
    Assume (H1)--(H3) and that $\lambda$ is not purely atomic. Then, for every Banach
    space $X$, the following are equivalent:
    \begin{enumerate}[(a), labelindent=\parindent, leftmargin=*]
        \item $X$ has the Radon-Nikod\'ym property,
        \item every $P$-martingale bounded in $L^1_X$ converges almost everywhere.
    \end{enumerate}
    Moreover, let $X$ have the Radon-Nikod\'ym property and let $(g_n)$ be a
    $P$-martingale bounded in $L^1_X$. Then there is a unique vector measure $\nu$ of
    bounded variation with
    \[
        \int f\dif\nu=\lim_{n\to\infty}\int g_nf\dif\lambda,\qquad f\in C_0(\Omega).
    \]
    The limit $g$ of $(g_n)$ is the density of the $\lambda$-continuous part of $\nu$ and
    satisfies $\|g\|_{L^1_X}\le\sup_k\|g_k\|_{L^1_X}$.
\end{theorem}

The implication (a)$\Rightarrow$(b) and the identification of the limit do not require
that $\lambda$ is not purely atomic. Their proof is given in
Sections~\ref{sec:nu}--\ref{sec:ab}, and the RNP of $X$ is only used to obtain the density
of the $\lambda$-continuous part of $\nu$.

The implication (b)$\Rightarrow$(a) is proved in Section~\ref{sec:ba}. Of the conditions
on the kernels, the proof only uses the uniform approximation (H3) and the bounds
\eqref{eq:rowcol}. Here, the assumption that $\lambda$ is not purely atomic cannot be
dropped. Indeed, if $\lambda$ is purely atomic, then $\Omega$ is, up to a null set, a
countable union of pairwise disjoint atoms $A_i$. Hence, every $\lambda$-continuous vector
measure $\nu$ of bounded variation has the density
$\sum_i\lambda(A_i)^{-1}\nu(A_i)\charfun_{A_i}$, and the proof of (a)$\Rightarrow$(b)
yields (b) for every Banach space $X$. Since the $P$-martingale constructed in
Section~\ref{sec:ba} is also uniformly bounded, the theorem remains true if (b) is only
required for $P$-martingales that are bounded in $L^1_X$ and in $L^p_X$, for any fixed
$1<p\le\infty$.

\subsection{Discussion of the conditions}\label{sec:discussion}
The conditions (H1)--(H3) are distilled from known properties of wavelet and spline
projectors, but they are much more general: they involve neither dilations nor polynomials
and make sense for all $\Omega$ and $\lambda$ as above. Each of them has a specific role
in the proof of Theorem~\ref{thm:main}. Condition (H3) replaces the convergence
$\bE(f|\mathscr F_j)\to f$ of conditional expectations with respect to a filtration
$(\mathscr F_j)$ in the martingale case. It ensures that a $P$-martingale bounded in
$L^1_X$ defines a vector measure $\nu$ (Proposition~\ref{prop:nu}) and, together with
(H2)(b), that $P_jg\to g$ almost everywhere for $g\in L^1_X$ (Lemma~\ref{lem:Pjconv}).

Condition (H2)(b) is a maximal inequality for measures. If the functions $\Psi_j(x,\cdot)$
are continuous, it follows from a weak type $(1,1)$ estimate for the maximal operator
\[
    \cM f(x)=\sup_j\int\Psi_j(x,y)|f(y)|\dif\lambda(y),
\]
i.e., from an estimate $\lambda(\{\cM f>t\})\le C\|f\|_{L^1}/t$ for all $f\in L^1$ and
$t>0$, by the approximation of measures by functions in Lemma~\ref{lem:approx}. Together
with the localization (H2)(a), it shows that measures singular to $\lambda$ do not
contribute to the almost everywhere limit (Lemma~\ref{lem:singular}). Condition (H2)(a)
follows from the pointwise localization
\begin{equation}\label{eq:ptloc}
    \lim_{j\to\infty}\sup_{y\notin V}\Psi_j(x,y)=0 \qquad\text{for every }x\in\Omega\text{
    and every open neighborhood }V\text{ of }x,
\end{equation}
which we verify for wavelets. Since \eqref{eq:ptloc} does not involve the measure
$\theta$, it is often easier to verify than (H2)(a), but it is less general; for the
spline projectors in Section~\ref{sec:splines}, we verify (H2)(a) directly.

Condition (H1) allows discontinuous kernels, such as those of the Haar system or of
piecewise constant splines. Because of the discontinuities, $g_m$ is in general not given
by $\int K_m(x,y)\dif\nu(y)$ (Remark~\ref{rem:haar}), and the upper semicontinuity of the
majorants $\Psi_j(x,\cdot)$ in (H2) is what allows us to control the error on the sets
$D_m$ (Theorem~\ref{thm:repr}).

\section{Proof of the main theorem}\label{sec:proof}
The proof of the implication (a)$\Rightarrow$(b) of Theorem~\ref{thm:main} proceeds in
several steps. First, we construct a vector measure $\nu$ from $(g_n)$
(Section~\ref{sec:nu}). Then, we prove two almost everywhere convergence results, which
show in particular that singular measures do not contribute to the limit
(Section~\ref{sec:aeconv}). Finally, we represent $g_m$ in terms of $\nu$ up to an error
on the discontinuity sets of the kernels (Section~\ref{sec:defect}). The first two steps
are analogous to the martingale case, whereas the last one is new and is where the upper
semicontinuity of the majorants enters. These steps are combined in Section~\ref{sec:ab},
and the converse is proved in Section~\ref{sec:ba}.

\subsection{A canonical vector measure}\label{sec:nu}

\begin{proposition}\label{prop:nu}
    Assume (H2) and (H3), let $X$ be a Banach space and let $(g_n)$ be a $P$-martingale
    bounded in $L^1_X$. Then there exists a unique vector measure $\nu:\mathscr B\to X$ of
    bounded variation such that
    \[
        \int f\dif\nu=\lim_{n\to\infty}\int g_nf\dif\lambda,\qquad f\in C_0(\Omega).
    \]
    Moreover, $|\nu|\le\mu$ for every weak$^*$-cluster point $\mu$ of
    $(\|g_n\|_X\dif\lambda)$ in $M(\Omega)$; in particular,
    $|\nu|(\Omega)\le\sup_k\|g_k\|_{L^1_X}$.
\end{proposition}
\begin{proof}
    The construction is the same as for the boundary measure of a harmonic function $u$ in
    the upper half-space with $\sup_{t>0}\|u(\cdot,t)\|_{L^1}<\infty$, see E.~M.~Stein and
    G.~Weiss~\cite[Chapter~II, Theorem~2.5]{SW}, or for the measure associated with a
    spline martingale~\cite[proof of Theorem~4.1]{Pa24}. For $f\in C_c(\Omega)$ and $m<n$,
    the symmetry of $K_m$ yields
    \begin{equation}\label{eq:symm}
        \int g_mf\dif\lambda=\int(P_mg_n)f\dif\lambda=\int g_nP_mf\dif\lambda,
    \end{equation}
    and hence
    \[
        \Big\|\int(g_n-g_m)f\dif\lambda\Big\|_X
        \le\sup_k\|g_k\|_{L^1_X}\|f-P_mf\|_\infty\to0
        \qquad(m\to\infty)
    \]
    by (H3), uniformly in $n>m$. Thus, $Tf=\lim_n\int g_nf\dif\lambda$ exists for $f\in
    C_c(\Omega)$, and hence for all $f\in C_0(\Omega)$, since $C_c(\Omega)$ is dense in
    $C_0(\Omega)$ and $\|\int g_nf\dif\lambda\|_X\le\sup_k\|g_k\|_{L^1_X}\|f\|_\infty$.
    Since $(\|g_n\|_X\dif\lambda)$ is bounded in $M(\Omega)$ and $C_0(\Omega)$ is
    separable, Alaoglu's theorem shows that this sequence has weak$^*$-cluster points. Let
    $\mu$ be any of them. Then $\mu(\Omega)\le\sup_k\|g_k\|_{L^1_X}$ and
    $\|Tf\|_X\le\int|f|\dif\mu$ for $f\in C_0(\Omega)$, so that Theorem~\ref{thm:dom}
    yields a unique vector measure $\nu$ of bounded variation with $Tf=\int f\dif\nu$, and
    $|\nu|\le\mu$. Since $\nu$ is determined by $T$ alone, it does not depend on the
    choice of $\mu$, which proves the assertions.
\end{proof}

\subsection{Two almost everywhere convergence results}\label{sec:aeconv}
Both results combine the maximal inequality (H2)(b) with an approximation argument. The
first one is the almost everywhere convergence $P_jg\to g$ for $g\in L^1_X$.

\begin{lemma}\label{lem:Pjconv}
    Assume (H2) and (H3). Then, for every Banach space $X$ and every $g\in L^1_X$, we have
    $P_jg\to g$ almost everywhere.
\end{lemma}
\begin{proof}
    By the majorant estimate \eqref{eq:Pjbound} and the maximal inequality (H2)(b),
    applied to $\theta=\|g\|_X\dif\lambda$, we have
    \[
        \lambda\big(\{\sup_j\|P_jg\|_X>t\}\big)\le\frac{C_\cM\|g\|_{L^1_X}}t,\qquad t>0.
    \]
    For $s=\sum_{i=1}^Nf_ix_i$ with $f_i\in C_c(\Omega)$ and $x_i\in X$, we have $P_js\to
    s$ in $L^\infty_X$ by (H3), and such functions are dense in $L^1_X$. Since
    $\limsup_j\|P_jg-g\|_X\le\sup_j\|P_j(g-s)\|_X+\|g-s\|_X$, we obtain
    \[
        \lambda\big(\{\limsup_j\|P_jg-g\|_X>2t\}\big)\le\frac{(C_\cM+1)\|g-s\|_{L^1_X}}t,
    \]
    and the right-hand side is arbitrarily small for a suitable choice of $s$.
\end{proof}

The second one shows that integrals of the majorants $\Psi_j$ with respect to a measure
that is singular to $\lambda$ tend to zero almost everywhere. This is the analogue of the
fact that, in the martingale case, the singular part of the limit measure does not affect
the almost everywhere limit~\cite[Theorem~V.2.9]{DU}. Here, we use that a singular measure
is concentrated, up to $\varepsilon$, on a compact null set.

\begin{lemma}\label{lem:singular}
    Assume (H2). Let $\theta$ be a finite positive Borel measure such that $\theta$ and
    $\lambda$ are mutually singular. Then
    \[
        \lim_{j\to\infty}\int\Psi_j(x,y)\dif\theta(y)=0
        \qquad\text{for almost every }x\in\Omega.
    \]
\end{lemma}
\begin{proof}
    Let $\varepsilon>0$. Since $\theta$ is concentrated on a $\lambda$-null set, the
    regularity of $\theta$ yields a compact $\lambda$-null set $F$ with
    $\theta(\Omega\setminus F)<\varepsilon$. We split the integral into the parts over $F$
    and over $\Omega\setminus F$. Since $\lambda(F)=0$, the localization (H2)(a) shows
    that $\int_F\Psi_j(x,y)\dif\theta(y)\to0$ for almost every $x\in\Omega$. Hence, for
    every $t>0$,
    \[
        \lambda\Big(\Big\{x:\limsup_{j\to\infty}\int\Psi_j(x,y)\dif\theta(y)>t\Big\}\Big)
        \le\lambda\Big(\Big\{x:
        \sup_j\int_{\Omega\setminus F}\Psi_j(x,y)\dif\theta(y)>t\Big\}\Big)
        \le\frac{C_\cM\varepsilon}t
    \]
    by the maximal inequality (H2)(b), applied to the restriction of $\theta$ to
    $\Omega\setminus F$. Since $\varepsilon>0$ was arbitrary, the left-hand side vanishes
    for every $t>0$, which proves the assertion.
\end{proof}

\subsection{A representation formula}\label{sec:defect}
Here, $X$ is an arbitrary Banach space. We show that a $P$-martingale bounded in $L^1_X$
is determined by the vector measure $\nu$ from Proposition~\ref{prop:nu}, up to an error
on the discontinuity sets $D_m$. If all functions $K_m(x,\cdot)$ are continuous, the
result is the identity $g_m(x)=\int K_m(x,y)\dif\nu(y)$ for almost every $x$. For
discontinuous kernels, this identity fails in general, as the following remark shows.

\begin{remark}\label{rem:haar}
    Let $\Omega=\bR$ and let $P_j$ be the projectors of the Haar multiresolution analysis,
    i.e., the conditional expectations with respect to the dyadic intervals of length
    $2^{-j}$, whose kernels are discontinuous at the points of $D_j=2^{-j}\bZ$. The
    functions
    \[
        g_n=2^n\charfun_{[-2^{-n},0)}\qquad\text{and}\qquad h_n=2^n\charfun_{[0,2^{-n})}
    \]
    form two $P$-martingales bounded in $L^1$. Their mass approaches the point $0$ from
    the left and from the right, respectively, and both $g_n\dif\lambda$ and
    $h_n\dif\lambda$ converge weak$^*$ to $\delta_0$. Thus, both yield the same measure
    $\nu=\delta_0$, although $g_m\ne h_m$. Consequently, $g_m$ is not determined by $\nu$:
    no matter how $K_m(x,\cdot)$ is defined on the null set $D_m$, we have $g_m\ne\int
    K_m(\cdot,y)\dif\nu(y)$ or $h_m\ne\int K_m(\cdot,y)\dif\nu(y)$. In
    Theorem~\ref{thm:repr} below, the difference between $g_m$ and $\int_{\Omega\setminus
    D_m}K_m(\cdot,y)\dif\nu(y)$ is controlled by the mass that $\mu=\delta_0$ puts on
    $D_m$.
\end{remark}

\begin{theorem}\label{thm:repr}
    Assume (H1)--(H3). Let $X$ be a Banach space, $(g_n)$ a $P$-martingale bounded in
    $L^1_X$ and $\nu$ the vector measure from Proposition~\ref{prop:nu}, and let $\mu\in
    M(\Omega)$ be a weak$^*$-cluster point of $(\|g_n\|_X\dif\lambda)$. Then, for almost
    every $x\in\Omega$ and all $m\in\bN$,
    \[
        \Big\|g_m(x)-\int_{\Omega\setminus D_m}K_m(x,y)\dif\nu(y)\Big\|_X
        \le\int_{D_m}\Psi_m(x,y)\dif\mu(y).
    \]
    In particular, $g_m(x)=\int K_m(x,y)\dif\nu(y)$ for almost every $x$ if
    $D_m=\emptyset$.
\end{theorem}
Integrating only over $\Omega\setminus D_m$ makes the estimate independent of the values
of $K_m(x,\cdot)$ on the null set $D_m$.
\begin{proof}
    By the definition of a $P$-martingale, and since there are only countably many pairs
    $m<n$, we have
    \[
        g_m(x)=\int K_m(x,y)g_n(y)\dif\lambda(y)
    \]
    for almost every $x$ and all $m<n$. Fix such an $x$ and $m$, write $f=K_m(x,\cdot)$
    and $\Psi=\Psi_m(x,\cdot)$, let $D=D_m$ be the closed null set from (H1), outside of
    which $f$ is continuous, and choose a subsequence $(n_k)$ with
    $\|g_{n_k}\|_X\dif\lambda\to\mu$. The idea is to split $f$ into a continuous part
    $f_c$, to which Proposition~\ref{prop:nu} applies, and the part near the discontinuity
    set $D$, which we estimate by the upper semicontinuous majorant $\Psi$.

    Let $\varepsilon>0$. By the regularity of $\mu$, there is an open set $V\supseteq D$
    with $\mu(V\setminus D)<\varepsilon$, and by Urysohn's lemma, there is a continuous
    function $\chi:\Omega\to[0,1]$ with $\chi=1$ on a neighborhood of $D$ and $\chi=0$
    outside of $V$. Put $f_c=f(1-\chi)$, so that $f=f_c+f\chi$. The function $f_c$ is
    continuous, since both factors are continuous outside of $D$ and $f_c$ vanishes on a
    neighborhood of every point of $D$. As $|f_c|\le\Psi$, we have $f_c\in C_0(\Omega)$.
    The function $\Psi\chi$ is bounded, upper semicontinuous and vanishes at infinity,
    since $\Psi$ has these properties and $\chi$ is continuous with $0\le\chi\le1$.

    Inserting $f=f_c+f\chi$ into $g_m(x)=\int fg_{n_k}\dif\lambda$, $n_k>m$, and into
    $\int_{\Omega\setminus D}f\dif\nu$, and using that $f_c$ vanishes on $D$, we obtain
    \[
        g_m(x)-\int_{\Omega\setminus D}f\dif\nu
        =\Big(\int f_cg_{n_k}\dif\lambda-\int f_c\dif\nu\Big)
        +\int f\chi g_{n_k}\dif\lambda-\int_{\Omega\setminus D}f\chi\dif\nu.
    \]
    As $k\to\infty$, the difference in brackets tends to zero by
    Proposition~\ref{prop:nu}, since $f_c\in C_0(\Omega)$. The two remaining integrals
    contain only the part $f\chi$ near $D$, and $|f\chi|\le\Psi\chi$ outside of the
    $\lambda$-null set $D$. For the integral with respect to $g_{n_k}\dif\lambda$,
    Lemma~\ref{lem:usc} yields
    \[
        \limsup_{k\to\infty}\Big\|\int f\chi g_{n_k}\dif\lambda\Big\|_X
        \le\limsup_{k\to\infty}\int\Psi\chi\|g_{n_k}\|_X\dif\lambda
        \le\int\Psi\chi\dif\mu,
    \]
    where $\int\Psi\chi\dif\mu\le\int_D\Psi\dif\mu+\varepsilon\sup\Psi$, since
    $0\le\chi\le1$, $\chi=0$ outside of $V$ and $\mu(V\setminus D)<\varepsilon$. Since
    $|\nu|\le\mu$, the norm of the integral with respect to $\nu$ is at most
    $\int_{V\setminus D}\Psi\dif\mu\le\varepsilon\sup\Psi$. Hence,
    \[
        \Big\|g_m(x)-\int_{\Omega\setminus D}f\dif\nu\Big\|_X
        \le\int_D\Psi\dif\mu+2\varepsilon\sup\Psi,
    \]
    and letting $\varepsilon\to0$ yields the assertion.
\end{proof}

\subsection{Proof of (a)\texorpdfstring{$\Rightarrow$}{=>}(b)}\label{sec:ab}

\begin{proof}[Proof of (a)$\Rightarrow$(b) and of the identification of the limit]
    Let $X$ have the RNP and let $(g_n)$ be a $P$-martingale bounded in $L^1_X$. Let $\nu$
    be the vector measure from Proposition~\ref{prop:nu} and $\nu=\nu_c+\nu_s$ its
    Lebesgue decomposition with respect to $\lambda$ (Theorem~\ref{thm:LD}). Since $\nu_c$
    is $\lambda$-continuous and of bounded variation and $X$ has the RNP, we have
    $\dif\nu_c=g\dif\lambda$ for some $g\in L^1_X$ with
    $\|g\|_{L^1_X}=|\nu_c|(\Omega)\le|\nu|(\Omega)\le\sup_k\|g_k\|_{L^1_X}$. Let $\mu$ be
    a weak$^*$-cluster point of $(\|g_n\|_X\dif\lambda)$. Since $\lambda(D_m)=0$, removing
    $D_m$ does not change the integral defining $P_mg$, i.e., $\int_{\Omega\setminus
    D_m}K_m(x,y)g(y)\dif\lambda(y)=P_mg(x)$ for all $x$. Thus, Theorem~\ref{thm:repr} and
    $|K_m(x,\cdot)|\le\Psi_m(x,\cdot)$ outside of $D_m$ yield, for almost every $x$ and
    all $m$,
    \[
        \|g_m(x)-P_mg(x)\|_X
        \le\int\Psi_m(x,y)\dif|\nu_s|(y)+\int_{D_m}\Psi_m(x,y)\dif\mu(y)
        \le\int\Psi_m(x,y)\dif\theta(y),
    \]
    with $\theta=|\nu_s|+\mu|_{D_\infty}$ and $D_\infty=\bigcup_mD_m$. The measure
    $\theta$ is finite, positive and concentrated on a $\lambda$-null set, so that
    $\theta$ and $\lambda$ are mutually singular. Thus, for almost every $x$ and all $m$,
    \[
        \|g_m(x)-g(x)\|_X\le\|P_mg(x)-g(x)\|_X+\int\Psi_m(x,y)\dif\theta(y),
    \]
    where the first term converges to zero almost everywhere by Lemma~\ref{lem:Pjconv} and
    the second one by Lemma~\ref{lem:singular}.
\end{proof}

As for martingales~\cite[Corollary~V.2.4]{DU}, more can be said if the functions
$\|g_n\|_X$ are uniformly integrable, i.e., if $\sup_n\int_A\|g_n\|_X\dif\lambda\to0$ as
$\lambda(A)\to0$. This holds, for instance, if $(g_n)$ is also bounded in $L^p_X$ for some
$p>1$. If $X$ has the RNP, we then have $g_m=P_mg$ for all $m$. Indeed, let
$\lambda(E)=0$. By the regularity of $\lambda$, there are open sets $U\supseteq E$ with
arbitrarily small $\lambda(U)$, and the measure $\mu$ in the proof above satisfies
$\mu(E)\le\mu(U)\le\sup_n\int_U\|g_n\|_X\dif\lambda$. Hence, $\mu$ is
$\lambda$-continuous. Since $|\nu_s|\le|\nu|\le\mu$, it follows that $\nu_s=0$ and
$\mu(D_\infty)=0$, i.e., $\theta=0$.

\subsection{Proof of (b)\texorpdfstring{$\Rightarrow$}{=>}(a)}\label{sec:ba}

\begin{proof}[Proof of (b)$\Rightarrow$(a)]
    Assume that $X$ fails the RNP. As in the martingale case, we construct a
    $P$-martingale bounded in $L^1_X$ that does not converge almost everywhere, since its
    limit would represent a non-representable operator.

    \textsc{Step 1: a non-representable operator.} By Theorem~\ref{thm:repop}, there is a
    bounded linear operator $T_0:L^1[0,1]\to X$ with $\|T_0\|\le1$ which is not
    representable.

    Since $\lambda$ is $\sigma$-finite and not purely atomic, there is a Borel set
    $S\subseteq\Omega$ with $0<\lambda(S)<\infty$ on which $\lambda$ has no atoms. With
    the bijection $\phi:S\to[0,1]$ from Theorem~\ref{thm:lcfacts}\,(iv), we define
    \[
        Tf=\lambda(S)\,T_0\big((f|_S)\circ\phi^{-1}\big),\qquad f\in L^1,
    \]
    where, as throughout, $L^1=L^1(\lambda)$. Since
    $\int_{[0,1]}|(f|_S)\circ\phi^{-1}|\dif\lambda_1=\lambda(S)^{-1}\int_S|f|\dif\lambda$,
    we have $\|Tf\|_X\le\int_S|f|\dif\lambda$. Moreover, if there were $g\in L^\infty_X$
    with $Tf=\int gf\dif\lambda$ for all $f\in L^1$, then applying this to $f=h\circ\phi$
    on $S$ and $f=0$ outside of $S$ would give $T_0h=\int(g\circ\phi^{-1})h\dif\lambda_1$
    for all $h\in L^1[0,1]$, which is impossible since $T_0$ is not representable. Thus,
    $T$ is not representable either.

    \textsc{Step 2: a $P$-martingale bounded in $L^1_X$.} Since $P_mP_n=P_m$ for $m\le n$,
    the $L^1$-valued functions $x\mapsto K_n(x,\cdot)$ formally form a $P$-martingale, and
    applying $T$ to them yields an $X$-valued $P$-martingale. To make this precise, let
    $g_n(x)=T(K_n(x,\cdot))$. By the kernel bounds \eqref{eq:rowcol}, the $L^1$-valued
    function $x\mapsto K_n(x,\cdot)$ is bounded by $C_\Psi$. It is weakly measurable by
    Fubini's theorem, applied on $A\times\Omega$ for $\lambda(A)<\infty$ using the first
    bound in \eqref{eq:rowcol}, and $L^1$ is separable, since $\Omega$ is second
    countable. Thus, it is strongly measurable by Pettis' measurability theorem, so $g_n$
    is strongly measurable with $\|g_n(x)\|_X\le C_\Psi$ and, by the second bound in
    \eqref{eq:rowcol},
    \[
        \|g_n\|_{L^1_X}\le\int\int_S|K_n(x,y)|\dif\lambda(y)\dif\lambda(x)
        \le C_\Psi\lambda(S).
    \]

    For $f\in L^1\cap L^\infty$, the kernel bounds \eqref{eq:rowcol} give $P_nf\in L^1\cap
    L^\infty$, and since bounded operators commute with Bochner integrals, the symmetry of
    $K_n$ yields
    \[
        \int g_nf\dif\lambda=T\Big(\int f(x)K_n(x,\cdot)\dif\lambda(x)\Big)=T(P_nf).
    \]
    Let $m\le n$ and $f\in L^1\cap L^\infty$. Then $P_mf\in V_m\subseteq V_n$, so that
    $P_nP_mf=P_mf$. As in the proof of Proposition~\ref{prop:nu}, the symmetry of $K_m$
    gives
    \[
        \int(P_mg_n)f\dif\lambda=\int g_nP_mf\dif\lambda=T(P_nP_mf)=T(P_mf)
        =\int g_mf\dif\lambda.
    \]
    Choosing $f=\charfun_A$ for all Borel sets $A$ with $\lambda(A)<\infty$, we obtain
    $P_mg_n=g_m$ almost everywhere, since $\lambda$ is $\sigma$-finite. Thus, $(g_n)$ is a
    $P$-martingale bounded in $L^1_X$.

    \textsc{Step 3: $(g_n)$ does not converge almost everywhere.} Suppose that $(g_n)$
    converges almost everywhere to some $g$. Then $\|g(x)\|_X\le C_\Psi$ for almost every
    $x\in\Omega$, so that $g\in L^\infty_X$. By Step~1,
    $\|Th\|_X\le\lambda(S)\|h\|_\infty$ for $h\in L^1\cap L^\infty$. For $f\in
    C_c(\Omega)$, applying this to $h=P_nf-f$, together with dominated convergence and the
    uniform approximation (H3), yields
    \[
        \int gf\dif\lambda=\lim_{n\to\infty}\int g_nf\dif\lambda
        =\lim_{n\to\infty}T(P_nf)=Tf.
    \]
    Both sides are continuous in $f$ with respect to the norm of $L^1$, and $C_c(\Omega)$
    is dense in $L^1$ by Theorem~\ref{thm:lcfacts}\,(ii). Hence, $Tf=\int gf\dif\lambda$
    for all $f\in L^1$, which contradicts Step~1. Thus, $(g_n)$ does not converge almost
    everywhere, and (b) fails.
\end{proof}

\section{Examples}\label{sec:examples}
In this section, we verify (H1)--(H3) for wavelet and spline projectors. In both cases,
$\lambda$ is Lebesgue measure, and we also write $|E|=\lambda(E)$. Since $\lambda$ has no
atoms, Theorem~\ref{thm:main} yields a characterization of the RNP.

\subsection{Wavelets} Let $(V_j)_{j\in\bZ}$ be a multiresolution analysis of $L^2(\bR^d)$
with a real-valued scaling function $\varphi$, see E.~Hern\'andez and G.~Weiss~\cite{HW}
or P.~Wojtaszczyk~\cite[Definition~5.4]{Wo}. In particular, the spaces $V_j$ are nested,
their union is dense in $L^2(\bR^d)$, $V_j=\{f(2^j\cdot):f\in V_0\}$, and the translates
$\varphi(\cdot-k)$, $k\in\bZ^d$, form an orthonormal basis of $V_0$. With
$\varphi_{j,k}(x)=2^{jd/2}\varphi(2^jx-k)$, the orthogonal projector $P_j$ onto $V_j$ has
the kernel
\[
    K_j(x,y)=\sum_{k\in\bZ^d}\varphi_{j,k}(x)\varphi_{j,k}(y)=2^{jd}K_0(2^jx,2^jy).
\]
We assume that $\varphi$ has a \emph{radial decreasing majorant} $W$, i.e.,
\[
    |\varphi(x)|\le W(|x|),\qquad x\in\bR^d,
\]
with a decreasing function $W:[0,\infty)\to[0,\infty)$ such that $W(0)<\infty$ and $\int
W(|x|)\dif x<\infty$. We denote by $D_\varphi$ the set of discontinuity points of the
scaling function $\varphi$.

\begin{corollary}\label{cor:wavelet}
    If the closure of $D_\varphi+\bZ^d$ is a null set, then (H1)--(H3) hold. In
    particular, Theorem~\ref{thm:main} applies to the wavelet projectors
    $(P_j)_{j\in\bN}$.
\end{corollary}

The assumptions are satisfied by continuous scaling functions with sufficient decay, such
as Daubechies scaling functions or orthonormal spline scaling functions. They are also
satisfied by the Haar scaling function $\varphi=\charfun_{[0,1)^d}$. In this case, the
closure of $D_\varphi+\bZ^d$ is the union of the hyperplanes $\{x:x_i=m\}$ with $m\in\bZ$
and $i=1,\dots,d$. Moreover, $P_j$ is the conditional expectation with respect to the
dyadic cubes of side length $2^{-j}$, so that Theorem~\ref{thm:main} contains the dyadic
case of Chatterji's theorem~\cite{Ch}. Complex-valued scaling functions can be treated in
the same way, using $K_j(y,x)=\overline{K_j(x,y)}$ instead of the symmetry of $K_j$.

\begin{proof}
    \textsc{Kernel estimate.} The sum $\sum_kW(|t-k|)$ is bounded in $t\in\bR^d$, since
    $W$ is decreasing and $W(|\cdot|)$ is integrable. As one of $|x-k|$ and $|y-k|$ is at
    least $|x-y|/2$, this yields the well-known estimate (see~\cite[Chapter~5,
    Lemma~3.12]{HW} for $d=1$)
    \[
        |K_0(x,y)|\le\sum_kW(|x-k|)W(|y-k|)\le C\,W(|x-y|/2)
    \]
    with a constant $C$ depending only on $W$ and $d$. We choose a continuous decreasing
    function $H\ge CW(\cdot/2)$ with $\int H(|x|)\dif x<\infty$, for instance
    $H(t)=C\int_{t-1}^tW(\max\{s,0\}/2)\dif s$. By scaling, we get
    \[
        |K_j(x,y)|\le\Psi_j(x,y):=2^{jd}H(2^j|x-y|).
    \]

    \textsc{(H1).} The $k$-th term of the series defining $K_j(x,\cdot)$ is continuous
    outside of $2^{-j}(D_\varphi+k)$ and bounded by $2^{jd}W(0)W(|2^jx-k|)$. Hence, the
    series converges uniformly in $y$, and $K_j(x,\cdot)$ is continuous outside of the
    union $2^{-j}(D_\varphi+\bZ^d)$, and hence outside of its closure
    $D_j=2^{-j}\,\overline{D_\varphi+\bZ^d}$, which is a closed null set by assumption.

    \textsc{(H2).} For all $x$ and $j$, the function $\Psi_j(x,\cdot)$ is continuous,
    vanishes at infinity and satisfies $\int\Psi_j(x,y)\dif y=\int H(|z|)\dif z$. Since
    $H$ is decreasing and $H(|\cdot|)$ is integrable, the classical bound for
    approximations of the identity~\cite[Chapter~III, \S2.2, Theorem~2]{St} shows that the
    maximal function $\sup_j\int\Psi_j(x,y)|f(y)|\dif y$ is at most a constant times the
    Hardy-Littlewood maximal function of $f$. Since the Hardy-Littlewood maximal operator
    is of weak type $(1,1)$, the maximal inequality (H2)(b) follows as explained in
    Section~\ref{sec:discussion}. For the localization (H2)(a), we show the pointwise
    version \eqref{eq:ptloc}. Since $H$ is decreasing and $H(|\cdot|)$ is integrable, we
    have $t^dH(t)\to0$ as $t\to\infty$, and hence, for every $\delta>0$,
    \[
        \sup_{|x-y|\ge\delta}\Psi_j(x,y)=2^{jd}H(2^j\delta)\to0\qquad(j\to\infty).
    \]

    \textsc{(H3).} Let $m(x)=\int K_0(x,y)\dif y$, so that $\int K_j(x,y)\dif y=m(2^jx)$
    by scaling. Let $f\in C_c(\bR^d)$ and $\delta>0$. Splitting the integral into the
    parts with $|x-y|<\delta$ and $|x-y|\ge\delta$ and substituting $z=2^j(x-y)$, we
    obtain, for almost every $x$,
    \begin{align*}
        |P_jf(x)-m(2^jx)f(x)|&=\Big|\int K_j(x,y)\big(f(y)-f(x)\big)\dif y\Big|
        \le\int\Psi_j(x,y)|f(y)-f(x)|\dif y\\
        &\le\omega_f(\delta)\int H(|z|)\dif z
        +2\|f\|_\infty\int_{|z|\ge2^j\delta}H(|z|)\dif z,
    \end{align*}
    with the modulus of continuity $\omega_f$ of $f$. The right-hand side does not depend
    on $x$, and it tends to zero as $j\to\infty$ and then $\delta\to0$, since $H(|\cdot|)$
    is integrable and $\omega_f(\delta)\to0$ as $\delta\to0$ by the uniform continuity of
    $f\in C_c(\bR^d)$.

    It remains to show that $P_j$ reproduces constants, i.e., that $m=1$ almost
    everywhere. This is well known, see~\cite[Chapter~5, Proposition~3.14]{HW} for $d=1$;
    we include a short proof. Choose $f\in C_c(\bR^d)$ with $f=1$ on $Q=[0,1]^d$. Since
    the union of the spaces $V_j$ is dense in $L^2(\bR^d)$, we have $P_jf\to f$ in
    $L^2(\bR^d)$, and the estimate above yields $\int_Q|m(2^jx)-1|^2\dif x\to0$ as
    $j\to\infty$. Since $K_0(x+k,y+k)=K_0(x,y)$ for $k\in\bZ^d$, the function $m$ is
    $\bZ^d$-periodic, so that this integral equals $\int_Q|m(x)-1|^2\dif x$ for every
    $j\in\bN$. Hence, $m=1$ almost everywhere.
\end{proof}

\begin{remark}[Wavelet partial sums]\label{rem:waveletsums}
    Corollary~\ref{cor:wavelet} extends to projectors that add the wavelets of each level
    gradually. Assume that the orthogonal complement of $V_j$ in $V_{j+1}$ has the
    orthonormal basis $\psi^\varepsilon_{j,k}(x)=2^{jd/2}\psi^\varepsilon(2^jx-k)$,
    $\varepsilon\in\{0,1\}^d\setminus\{0\}$, $k\in\bZ^d$, with real-valued wavelets
    $\psi^\varepsilon$; for $d=1$, this is the mother wavelet $\psi$. Since the decay of
    the wavelets does not follow from that of $\varphi$ in general, we assume that each
    $\psi^\varepsilon$ has a radial decreasing majorant, which we may take to be $W$ after
    enlarging $W$. This holds, for instance, for tensor products of Daubechies or Haar
    wavelets. As $\psi^\varepsilon\in V_1$, we may also assume that $\psi^\varepsilon$ is
    continuous outside of the closed null set $\frac12\,\overline{D_\varphi+\bZ^d}$.

    Let $Q_n$ be the orthogonal projector onto
    $V_{j(n)}\oplus\overline{\lin}\{\psi^\varepsilon_{j(n),k}:(\varepsilon,k)\in A_n\}$,
    with $j(n)\to\infty$ and index sets $A_n$ such that these spaces are nested. Then
    Theorem~\ref{thm:main} applies to $(Q_n)$. For $d=1$, for instance, the wavelets of
    each level $j$ can be added from left to right by taking the spaces
    $V_j\oplus\overline{\lin}\{\psi_{j,k}:k\le m_i\}$ for finitely many $m_1<\dots<m_r$,
    followed by $V_{j+1}$.

    To verify (H1)--(H3), let $j=j(n)$. The kernel of $Q_n$ is
    $K_j(x,y)+\sum_{(\varepsilon,k)\in
    A_n}\psi^\varepsilon_{j,k}(x)\psi^\varepsilon_{j,k}(y)$, so the proof of
    Corollary~\ref{cor:wavelet} gives (H1) and (H2) with the majorant $2^d\Psi_j$. For
    (H3), let $f\in C_c(\bR^d)$. Since $\psi^\varepsilon_{j,k}$ lies in the range of
    $P_{j+1}-P_j$, we have $\langle f,\psi^\varepsilon_{j,k}\rangle=\langle
    P_{j+1}f-P_jf,\psi^\varepsilon_{j,k}\rangle$. Moreover,
    $\|\psi^\varepsilon_{j,k}\|_{L^1}\le C2^{-jd/2}$ and
    $\sum_k|\psi^\varepsilon_{j,k}(x)|\le C2^{jd/2}$ for all $x\in\bR^d$, with a constant
    $C$ depending only on $W$ and $d$. Hence,
    \[
        \|Q_nf-f\|_\infty\le\|P_jf-f\|_\infty+(2^d-1)C^2\|P_{j+1}f-P_jf\|_\infty,
    \]
    which tends to zero by (H3) for $(P_j)$.
\end{remark}

\subsection{Spline projectors}\label{sec:splines}

\textsc{Spline spaces.} Let $\Delta$ be a finite knot sequence in $[a,b]$ containing $a$
and $b$. The \emph{grid intervals} of $\Delta$ are the intervals between consecutive
knots, chosen so that they form a partition of $[a,b]$, and the \emph{mesh} $|\Delta|$ is
the maximal length of a grid interval. For $r\in\bN$, we denote by
$\splinespace_r(\Delta)$ the space of functions on $[a,b]$ which are polynomials of degree
less than $r$ on each grid interval and $r-2$ times continuously differentiable on
$[a,b]$. For $r=1$, these are the piecewise constant functions.

\textsc{One-dimensional estimates.} Let $P_{\Delta,r}$ be the orthogonal projector onto
$\splinespace_r(\Delta)$ in $L^2[a,b]$, and let $K_{\Delta,r}$ be its kernel. We write
$(I_i)$ for the grid intervals of $\Delta$ and $I_{ij}$ for the convex hull of $I_i\cup
I_j$. We use two well-known facts: the kernel decays geometrically away from the diagonal,
and $P_{\Delta,r}$ is bounded on $L^\infty$ uniformly in the knot sequence.

\begin{theorem}[{\cite[Lemma~2.1]{PS}, \cite{Sh}}]\label{thm:splinefacts}
    There are constants $C>0$ and $q\in(0,1)$, depending only on $r$, such that for every
    knot sequence $\Delta$
    \[
        |K_{\Delta,r}(s,t)|\le\frac{Cq^{|i-j|}}{|I_{ij}|},\qquad s\in I_i,\ t\in I_j,
    \]
    and $\|P_{\Delta,r}\|_{L^\infty\to L^\infty}\le C$.
\end{theorem}

Accordingly, we define a majorant $\psi_{\Delta,r}$ of the kernel $K_{\Delta,r}$ by
\[
    \psi_{\Delta,r}(s,t)=\frac{Cq^{|i-j|}}{|I_{ij}|}
    \qquad\text{for }s\in I_i\text{ and }t\text{ in the interior of }I_j,
\]
and if $t$ is a knot, we take the maximum of the adjacent values, so that
$\psi_{\Delta,r}(s,\cdot)$ is an upper semicontinuous step function.

\textsc{Tensor product spline projectors.} Let $\Omega=[a,b]^d$ with $d\ge1$, and let
$k=(k_1,\dots,k_d)\in\bN^d$. For $\ell=1,\dots,d$, let $(\Delta_n^\ell)_n$ be an
increasing sequence of knot sequences, and let $P_n$ be the orthogonal projector onto the
tensor product space
$\splinespace_{k_1}(\Delta_n^1)\otimes\cdots\otimes\splinespace_{k_d}(\Delta_n^d)$. Then
$P_n=P_n^1\otimes\cdots\otimes P_n^d$ with $P_n^\ell=P_{\Delta_n^\ell,k_\ell}$, and the
kernel of $P_n$ and our majorant are
\[
    K_n(x,y)=\prod_{\ell=1}^dK_n^\ell(x_\ell,y_\ell),\qquad
    \Psi_n(x,y)=\prod_{\ell=1}^d\Psi_n^\ell(x_\ell,y_\ell),
\]
with $K_n^\ell=K_{\Delta_n^\ell,k_\ell}$ and $\Psi_n^\ell=\psi_{\Delta_n^\ell,k_\ell}$.
Taking the largest of the constants of Theorem~\ref{thm:splinefacts} for
$r=k_1,\dots,k_d$, we may assume that $C$ and $q$ depend only on $k$.

\textsc{A maximal inequality.} For $d\ge2$, the maximal operator associated with the
majorants $\Psi_n$ is of the type of the strong maximal operator, which is not of weak
type $(1,1)$. This is overcome by the following maximal inequality, which uses that the
grids are nested.

\begin{theorem}[{\cite[Theorem~3.2 and Remark~3.6]{Pa24}}]\label{thm:tensormax}
    There is a constant $C_\cM$, depending only on $k$ and $d$, such that for every finite
    positive Borel measure $\theta$ on $\Omega$ and every $t>0$,
    \[
        \lambda\Big(\Big\{x:\sup_n\int\Psi_n(x,y)\dif\theta(y)>t\Big\}\Big)
        \le\frac{C_\cM\,\theta(\Omega)}t.
    \]
\end{theorem}
In~\cite{Pa24}, the maximal function is written as a sum over the closures of the
rectangles formed by the grid intervals, which dominates $\int\Psi_n(x,y)\dif\theta(y)$ up
to a constant factor.

\begin{corollary}\label{cor:spline}
    If $|\Delta_n^\ell|\to0$ as $n\to\infty$ for every $\ell$, then (H1)--(H3) hold. In
    particular, Theorem~\ref{thm:main} applies to the spline projectors $(P_n)$.
\end{corollary}

Since (H1) allows discontinuities on closed null sets, all orders $k_\ell\ge1$ are
included. For $k_\ell\ge2$, the kernel is continuous in the variable $y_\ell$. For
$k_\ell=1$, the one-dimensional projector in direction $\ell$ is the conditional
expectation with respect to the grid intervals of $\Delta_n^\ell$, and its kernel is
discontinuous at the knots. In particular, for $k=(1,\dots,1)$, the operators $P_n$ are
the conditional expectations with respect to the rectangles formed by the grid intervals,
and Corollary~\ref{cor:spline} contains the martingale case for these filtrations.

\begin{proof}
    \textsc{(H1).} The function $K_n(x,\cdot)$ is a polynomial on each rectangle formed by
    the grid intervals, and hence continuous outside of
    $D_n=\{y:y_\ell\in\Delta_n^\ell\text{ for some }\ell\}$. This set is the intersection
    of $\Omega$ with a finite union of hyperplanes and thus a closed null set.

    \textsc{(H2).} Theorem~\ref{thm:splinefacts} gives $|K_n(x,y)|\le\Psi_n(x,y)$ for
    $y\notin D_n$. The function $\Psi_n(x,\cdot)$ is upper semicontinuous by construction
    and vanishes at infinity, as $\Omega$ is compact, and $\int\Psi_n(x,y)\dif
    y\le(C(1+q)/(1-q))^d$ for all $x$ and $n$, since $|I_j|\le|I_{ij}|$. The maximal
    inequality (H2)(b) is Theorem~\ref{thm:tensormax}.

    For the localization (H2)(a), let $\theta$ be a finite positive Borel measure, $F$ a
    closed set and $x\notin F$, so that $\delta=\dist(x,F)>0$. Then every $y\in F$ has a
    coordinate $\ell$, depending on $y$, with $|x_\ell-y_\ell|\ge\delta/\sqrt d$. In this
    coordinate, the number of grid intervals of $\Delta_n^\ell$ between $x_\ell$ and
    $y_\ell$ tends to infinity, since $|\Delta_n^\ell|\to0$. Hence, the geometric decay of
    the one-dimensional majorant yields $\Psi_n^\ell(x_\ell,y_\ell)\le\eta_n$ for a
    sequence $\eta_n\to0$ that does not depend on $y$. Estimating this factor of
    $\Psi_n(x,y)$ by $\eta_n$ and summing over all possible values of $\ell$, we obtain
    \[
        \int_F\Psi_n(x,y)\dif\theta(y)
        \le\eta_n\sum_{\ell=1}^d
        \int\prod_{\ell'\ne\ell}\Psi_n^{\ell'}(x_{\ell'},y_{\ell'})\dif\theta(y).
    \]
    For $d=1$, the right-hand side is $\eta_n\theta(\Omega)$. For $d\ge2$, the $\ell$-th
    integral does not depend on $x_\ell$ and is the integral in
    Theorem~\ref{thm:tensormax} in dimension $d-1$, with $\theta$ replaced by its image
    under the projection that deletes the $\ell$-th coordinate. By that theorem with
    $t\to\infty$, the supremum over $n$ of this integral is finite for almost every $x$.
    Since $\eta_n\to0$, we obtain $\int_F\Psi_n(x,y)\dif\theta(y)\to0$ for almost every
    $x\notin F$.

    \textsc{(H3).} By Theorem~\ref{thm:splinefacts}, the projectors $P_n$ are bounded on
    $L^\infty$ by a constant $M$ independent of $n$, since their kernels are products of
    the one-dimensional kernels. For $f\in C(\Omega)$ and every $s$ in the range of $P_n$,
    we thus have
    \[
        \|P_nf-f\|_\infty=\|(P_n-I)(f-s)\|_\infty\le(M+1)\|f-s\|_\infty.
    \]
    Since the mesh tends to zero in every direction, there are $s_n$ in the range of $P_n$
    with $\|f-s_n\|_\infty\to0$. Choosing $s=s_n$ yields (H3).
\end{proof}

\textsc{Relation to known results.} For $d=1$, Corollary~\ref{cor:spline} recovers the
case $|\Delta_n^1|\to0$ of~\cite{MP,Pa20}. For $d\ge1$, it recovers the case
of~\cite{Pa24} in which the filtration generates the Borel $\sigma$-algebra. Arbitrary
knot sequences are treated in these papers as well; without the assumption
$|\Delta_n^\ell|\to0$, the localization (H2)(a) fails on grid intervals that are never
refined.

\textsc{Further knot sequences.} Corollary~\ref{cor:spline} and its proof carry over to
splines on $\bR^d$ with bi-infinite knot sequences whose mesh tends to zero, once
Theorem~\ref{thm:splinefacts} is extended to bi-infinite knot sequences by a limit
argument. Theorem~\ref{thm:tensormax} remains valid, since the corresponding proof
in~\cite{Pa24} carries over without change.

Knots of higher multiplicity, which lower the smoothness of the splines, can be included
as well. If a knot of $\Delta_n^\ell$ has multiplicity $\kappa\le k_\ell$, the functions
in the spline space are only required to be $k_\ell-1-\kappa$ times continuously
differentiable at this knot. The spaces are increasing as long as the multiplicity of a
knot never decreases from $\Delta_n^\ell$ to $\Delta_{n+1}^\ell$; it may increase up to
$k_\ell$. Theorem~\ref{thm:splinefacts} extends to such knot sequences, with $(I_i)$ still
the grid intervals between distinct knots: apply it to knot sequences with distinct knots
and let some of the knots converge to each other. Since Theorem~\ref{thm:tensormax} and
the proof of Corollary~\ref{cor:spline} depend only on the grid intervals, they carry over
without change.

If all knots of $\Delta_n^\ell$ have multiplicity $k_\ell$, the one-dimensional projector
in direction $\ell$ is the orthogonal projector onto the functions that are polynomials of
degree less than $k_\ell$ on each grid interval. Its kernel is discontinuous at the knots,
but for $k_\ell\ge2$, the projector is not a conditional expectation. It is, however, a
special case of the local orthonormal systems studied by J.~Gulgowski, A.~Kamont and the
author~\cite{GKP} with respect to unconditionality in $L^p$, $1<p<\infty$, and it is
dominated pointwise by conditional expectations~\cite[Theorem~4.4]{GKP}.

\subsection{Extensions of the framework}\label{sec:extensions}
\textsc{Non-symmetric kernels.} The proof of the implication (a)$\Rightarrow$(b) in
Theorem~\ref{thm:main} uses neither that $P_j$ is a projector nor that it is orthogonal.
The symmetry of $K_j$ only enters through the second bound in \eqref{eq:rowcol} and
through the identity \eqref{eq:symm} in the proof of Proposition~\ref{prop:nu}. Hence, the
implication (a)$\Rightarrow$(b) extends to non-symmetric kernels if, in addition,
$\int|K_j(x,y)|\dif\lambda(x)$ is bounded in $y$ for each $j$ and
$\|P_j^Tf-f\|_\infty\to0$ for $f\in C_c(\Omega)$, where $P_j^T$ is the operator with the
transposed kernel $K_j(y,x)$. Examples are the projectors associated with sufficiently
regular biorthogonal wavelets of A.~Cohen, I.~Daubechies and J.-C.~Feauveau~\cite{CDF}.

\textsc{Poisson integrals.} Let $p_t$ be the Poisson kernel of the upper half-space
$\bR^{d+1}_+$, let $u:\bR^{d+1}_+\to X$ be harmonic with
$\sup_{t>0}\|u(\cdot,t)\|_{L^1_X}<\infty$, and let $(t_n)$ be a strictly decreasing null
sequence. Since $u(\cdot,s+t)=p_s*u(\cdot,t)$ for $s,t>0$ (see~\cite[Chapter~II,
Lemmas~2.6 and~2.7]{SW} for the scalar case; the vector-valued case follows by applying
functionals), the functions $g_n=u(\cdot,t_n)$ satisfy $g_m=P_{m,n}g_n$ for $m<n$, with
the convolution operators $P_{m,n}f=p_{t_m-t_n}*f$. These operators are not projectors and
depend on both $m$ and $n$. However, as observed above, the proof of (a)$\Rightarrow$(b)
does not use that the operators are projectors. It extends to this situation with minor
changes, since $\|p_{t_m-t_n}\|_{L^1}=1$, $\sup_{n>m}\|P_{m,n}f-f\|_\infty\to0$ as
$m\to\infty$ for $f\in C_c(\bR^d)$, and $p_{t_m-t_n}\to p_{t_m}$ uniformly as
$n\to\infty$. Here, the kernels $K_m(x,y)=p_{t_m}(x-y)$ satisfy (H1)--(H3) as for
wavelets.

Conversely, as in the proof of~\cite[Theorem~2.2]{Bl} for the disc, the proof of
(b)$\Rightarrow$(a) applies to $u(x,t)=T(p_t(x-\cdot))$ with a non-representable operator
$T$ as in Step~1 of Section~\ref{sec:ba}. Here, the semigroup property $p_s*p_r=p_{s+r}$
replaces $P_mP_n=P_m$. Thus, $X$ has the RNP if and only if $u(\cdot,t_n)$ converges
almost everywhere for every such $u$.

For harmonic functions $u$ in the unit disc with
$\sup_{0<r<1}\|u(r\,\cdot)\|_{L^p_X}<\infty$, where the norm is taken over the unit
circle, the corresponding characterization of the RNP is due to~\cite[Theorem~2 and
Remark~1]{BD} for $1<p<\infty$ and to~\cite[Theorem~2.1]{He} for $p=1$. See
also~\cite[Theorem~2.2]{Bl} for harmonic functions in the disc whose radial maximal
function lies in $L^p$, $1\le p\le\infty$, and~\cite[Theorem~1.1]{PR} for starlike
Lipschitz domains in $\bR^n$, $n\ge3$, with nontangential maximal function in $L^p$. For
$d=1$, \cite[Theorem~2.1]{He} even yields nontangential limits under the RNP, by mapping
the half-plane conformally onto the disc.

\subsection*{Acknowledgments}
This research was funded in whole or in part by the Austrian Science Fund (FWF)
10.55776/PAT2670026.

\end{document}